\documentclass[12pt]{amsart}
\usepackage[english]{babel}
\usepackage{amsmath,amsfonts,amscd,bezier,amsthm,amssymb}
\usepackage{mathrsfs,mathtools}
\usepackage{xcolor}
\usepackage[noadjust]{cite}
\usepackage{graphicx}
\usepackage{float}
\usepackage{comment}
\usepackage{enumitem,xfrac,nccmath}
\usepackage{tasks, multicol,yhmath}
\usepackage{hyperref}
\usepackage{tikz}
\usepackage{bm}
\usetikzlibrary{calc}

\usepackage[skip=10pt plus1pt, indent=15pt]{parskip}

\usepackage[pagewise]{lineno}

\newtheorem{theorem}{Theorem}[section]

\newtheorem{proposition}[theorem]{Proposition}
\theoremstyle{definition}
\newtheorem{definition}[theorem]{Definition}
\newtheorem{remark}[theorem]{Remark}

\DeclareMathOperator{\supp}{supp}
\DeclareMathOperator{\ran}{ran}

\numberwithin{equation}{section}

\allowdisplaybreaks

\makeatletter
\DeclareRobustCommand{\eqrefp}[2]{%
	\textup{\tagform@{\refp{#1}{#2}}}}
\makeatother
\DeclareRobustCommand{\refp}[2]{%
	\expandafter\ifx\csname r@#1\endcsname\relax
	\textbf{??}%
	\else
	\edef\areferencia{\ref{#1}-)}%
	\expandafter\eqrefpaux\areferencia-#2%
	\fi}
\def\eqrefpaux#1-#2){#1}

\title[All Bishop operators have hyperinvariant subspaces]{All Bishop operators have hyperinvariant subspaces}

\author[E. A. Gallardo-Gutiérrez]{Eva A. Gallardo-Gutiérrez}
\address[E. A. Gallardo-Gutiérrez]{Departamento de Análisis Matemático y Matem\'atica Aplicada, Facultad de Ciencias Matemáticas, Universidad Complutense de Madrid, Pl. de las Ciencias 3, 28040 Madrid, Spain \& Instituto de Ciencias Matematicas ICMAT, Madrid, Spain.}
\email{eva.gallardo@mat.ucm.es}

\author[M. Monsalve-López]{Miguel Monsalve-López}
\address[M. Monsalve-López]{Departamento de Análisis Matemático y Matem\'atica Aplicada, Facultad de Ciencias Matemáticas, Universidad Complutense de Madrid, Pl. de las Ciencias 3, 28040 Madrid, Spain.}
\email{migmonsa@ucm.es}

\thanks{%
	The work of both authors was partially supported by the grant PID2025-169474NB-C21 from the Spanish Ministry of Science and Innovation. The first author is also supported by the Spanish Ministry of Science and Innovation, through the ``Severo Ochoa Programme for Centres of Excellence in R\&D'' CEX2023-001347.
}



\date{\today}

\begin{document}

	\begin{abstract}
		Introduced by E.~Bishop in the 1950s, the Bishop operators $T_\alpha f(t) := t f(\{t+\alpha\})$ on $L^2[0,1)$ were originally proposed as candidate counterexamples to the Invariant Subspace Problem on Hilbert spaces. In this article, we settle the invariant subspace problem for Bishop operators by proving that for every irrational $\alpha \in (0,1)$, $T_\alpha$ admits a non-trivial closed invariant subspace. Moreover, they admit non-trivial closed hyperinvariant subspaces. Our approach uses the Haagerup--Schultz invariant subspace theorem in $\mathrm{II}_1$ factors to associate subsets of the spectral boundary $\partial\sigma(T_\alpha)$ with $T_\alpha$-hyperinvariant subspaces. More generally, for weighted translation operators $T_{\phi,\varphi} f(\omega) := \phi(\omega)f(\varphi(\omega))$ on $L^2(\Omega, \mu)$, where $(\Omega, \mu)$ is a non-atomic probability space, $\varphi : \Omega \to \Omega$ is an ergodic measure-preserving transformation, and $\phi \in L^\infty(\Omega, \mu)$, we prove the existence of non-trivial closed hyperinvariant subspaces whenever $\int_\Omega \log |\phi| \,\mathrm{d}\mu > -\infty$.
	\end{abstract}
	
	\maketitle

	\section{Introduction}

	The structural analysis of the lattice of closed invariant subspaces for bounded linear operators remains one of the most profound and historically enduring problems in functional analysis. Let $X$ be an infinite-dimensional, separable complex Banach space, and let $\mathcal{B}(X)$ denote the Banach algebra of bounded linear operators on $X$. The \emph{Invariant Subspace Problem} (ISP) formally asks whether every operator $T \in \mathcal{B}(X)$ admits a non-trivial closed invariant subspace, i.e., a closed subspace $\mathcal{M}$ such that $\{0\} \subsetneq \mathcal{M} \subsetneq X$ and $T(\mathcal{M}) \subseteq \mathcal{M}$. While seminal affirmative results were established for specific classes of operators: such as compact operators by von Neumann (unpublished) and Aronszajn–Smith \cite{MR65807}, or operators commuting with a non-zero compact operator by Lomonosov \cite{MR420305}; the general problem was famously resolved in the negative for Banach spaces through the counterexamples constructed by Enflo \cite{MR892591} and Read \cite{MR749447,MR806634}, who constructed counterexamples in classical spaces such as $\ell_1$ and $c_0$. At the present time, the Invariant Subspace Problem remains unsolved both in Hilbert spaces and reflexive Banach spaces.

	A natural strengthening of the ISP is the \emph{Hyperinvariant Subspace Problem} (HSP). A closed subspace $\mathcal{M}$ is said to be hyperinvariant for $T$ if it is invariant under every operator $S$ in the commutant $\{T\}'$ (i.e., every operator $S \in \mathcal{B}(X)$ such that $ST = TS$). The HSP asks whether every operator $T$ that is not a scalar multiple of the identity admits a non-trivial hyperinvariant subspace. For decades, constructing operators devoid of hyperinvariant subspaces was an open problem of extreme difficulty. However, very recently, a counterexample to the HSP seems to have been developed by OpenAI \cite{OPENAI}. Their proof relies on a highly intricate construction rooted in $2$-adic structures, backward intertwiners, and specific classes of weighted shifts. The existence of these pathological counterexamples underscores the necessity of studying concrete families of operators whose lattices of (hyper-)invariant subspaces can be handled, and so they might serve as testing grounds or models for several operator theory techniques.
	
	Historically, one of the most famous candidates proposed as a potential counterexample to the ISP was the family of \emph{Bishop operators}. Introduced by Errett Bishop in the fifties, the classical Bishop operator $T_\alpha$ acting on $L^2[0, 1)$ is defined by:
	\[
	T_\alpha f (t) = t f(\{t + \alpha\})
	\]
	where $\{\cdot\}$ denotes the fractional part and $\alpha \in (0, 1)$ is an irrational number. The operator $T_\alpha$  intertwines the geometric scaling of the multiplication operator $M_t$ with the ergodic properties of the translation operator $R_\alpha f(t) = f(\{t + \alpha\})$. Due to the ergodicity of irrational rotations, the cyclic behavior of $T_\alpha$ is highly complex: making the identification of its invariant subspaces an elusive conundrum for decades. As a particular instance of a \emph{weighted translation operator}, Bishop operators were firstly studied by Parrott \cite{MR2614859} in his Ph.D. thesis: analyzing their spectra, numerical ranges and reducing subspaces. In particular, Parrott computed their spectra, showing that
	\[
	\sigma(T_\alpha) = \{\lambda \in \mathbb{C} : |\lambda| \leq e^{-1}\}
	\]
	independently of the irrational $\alpha \in (0,1)$, and proved that $T_\alpha$ always lacks point spectrum. See also \cite{MR1058974} for further results.
	
	Over the years, extensive partial results have found vast classes of irrational numbers whose associated Bishop operators $T_\alpha$ do possess non-trivial hyperinvariant subspaces. In a groundbreaking article, Davie \cite{MR353015} proved that $T_\alpha$ has a non-trivial hyperinvariant subspace whenever $\alpha$ is a non-Liouville number. Davie’s idea hinged on delicate resolvent estimations which strongly depend on the Diophantine nature of the irrational number $\alpha$. The machinery underneath Davie's proof is a functional calculus over regular Beurling algebras originally devised by Wermer \cite{MR50799} and outperformed by Atzmon \cite{MR739792} in 1975. In a nutshell, the idea is the following: if there exist non-zero vectors  $x \in X$ and $y \in X^*$, on a separable complex Banach space $X$, such that
	\[
	\sum_{n \in \mathbb{Z}} \frac{\log\|T^n x\|_X}{1 + n^2} < + \infty \quad \text{and} \quad \sum_{n \in \mathbb{Z}} \frac{\log\|T^{*\,n} y\|_{X^*}}{1 + n^2} < + \infty,
	\]
	then, a functional calculus having partitions of unity allows to decompose the spectrum $\sigma(T)$ into local spectral manifolds which, under additional hypotheses, turn out to be non-zero and non-dense (see, for instance, \cite{MR4208113} and the manuscript by Laursen and Neumann \cite{MR1747914}). In 2008, Flattot \cite{MR2487940} pushed this method further: improving the estimations of the asymptotic growth of the iterates of $T_\alpha$ acting on suitable $L^p$-functions, he was able to provide a larger class of irrationals ---including some Liouville numbers---. Finally, in \cite{MR4136602}, the authors (along with Chamizo and Ubis) considerably extended this set of admissible irrationals after a careful analytic number theory approach. By exploiting precise arithmetic properties of the continued fraction of $\alpha$ and using sophisticated estimates for exponential sums, they significantly enlarged the class of Liouville numbers for which the corresponding Bishop operators are guaranteed to possess non-trivial hyperinvariant subspaces. Moreover, they revealed that the irrational numbers failing to satisfy their condition set up in \cite[Thm. 3.7]{MR4136602} exhibit such extreme Diophantine properties that Atzmon's theorem can no longer be applied (see \cite[Thm. 4.1]{MR4136602}). This brick wall corroborates the necessity of exploring alternative tools to construct invariant subspaces for Bishop operators, an approach which has been addressed in recent years along distinct avenues: for example, the local spectral theoretic approach proposed by the authors in \cite{MR4208113} or, more recently, the study from the dynamical perspective done by B\'ehani in \cite{MR4562057}.
	
	In this article, we fully answer this 70-year-old open problem in $L^2[0,1)$, showing that, at least in the Hilbert space framework, given any irrational $\alpha \in (0,1)$, a rupture of the spectral symmetry in $\partial\sigma(T_\alpha)$ yields a rich spectral decomposition for $T_\alpha$, which inherently provides a non-trivial lattice of hyperinvariant subspaces. Although in \cite{MR4208113}, the authors suggested that the usage of local spectral theory to address this question might prove fruitful, our primary tool in this article is the Haagerup--Schultz invariant subspace theorem for general $\mathrm{II}_1$-factors \cite[Thm. 1.1]{MR2511586}, while the spectral splitting is made via Brown measures \cite{MR866489}. All these techniques appear to be intimately related as shown, for instance, in \cite[Sect. 9]{MR2511586}.
	
	\begin{theorem}\label{thm:bishop-operators}
		Let $\alpha \in (0,1)$ be any irrational number. Then, the Bishop operator $T_\alpha$ acting on $L^2[0,1)$ possesses non-trivial hyperinvariant subspaces.
	\end{theorem}
	
	In this work, we will consider a more general framework: \emph{ergodic weighted translation operators}. Recall that a weighted translation operator is formed by the composition of two nicely behaved operators. Firstly, given $\phi \in L^\infty(\Omega, \mu)$, the \emph{multiplication operator}
	\[
	\begin{aligned}
		M_\phi : L^2(\Omega, \mu) &\longrightarrow L^2(\Omega, \mu) \\
		f &\longmapsto (M_\phi f)(\omega) := \phi(\omega) f(\omega),
	\end{aligned}
	\]
	which possesses infinitely many hyperinvariant subspaces (for instance, those subspaces consisting of functions supported on measurable subsets $E \subset \Omega$ with $0 < \mu(E) < \mu(\Omega)$). Secondly, for an invertible measure-preserving transformation $\varphi : (\Omega, \mu) \to (\Omega, \mu)$ with measurable inverse, define the \emph{translation} (or \emph{composition}) \emph{operator}
	\[
	\begin{aligned}
		C_\varphi : L^2(\Omega, \mu) &\longrightarrow L^2(\Omega, \mu) \\
		f &\longmapsto (C_\varphi f)(\omega) := f(\varphi(\omega)).
	\end{aligned}
	\]
	Clearly, $C_\varphi$ is unitary and therefore also admits a rich collection of hyperinvariant subspaces. In that setting, the \emph{weighted translation operator} is defined by $T_{\phi, \varphi} := M_\phi C_\varphi$, i.e.
	\[
		\begin{aligned}
			T_{\phi, \varphi} : L^2(\Omega, \mu) &\longrightarrow L^2(\Omega, \mu) \\
			f &\longmapsto (T_{\phi,\varphi} f)(\omega) := \phi(\omega)\cdot f(\varphi(\omega)).
		\end{aligned}
	\]
	
	As noted above, weighted translation operators were first studied in depth by Parrott \cite{MR2614859}. Subsequently, Bastian \cite{MR2623430} established unitary invariants for certain classes of these operators and investigated their subnormality and hyponormality. Petersen \cite{MR402532} later obtained results on the commutant of weighted translation operators.
	
	Despite these advances, little is known about the hyperinvariant (or even invariant) subspaces of weighted translation operators. Beyond the aforementioned results regarding Bishop operators, the most notable contributions addressing hyperinvariant subspaces for broader classes of weighted translation operators are due to MacDonald: in \cite{MR1058974}, he extended Davie's functional calculus approach to establish the existence of non-trivial hyperinvariant subspaces for Bishop-type operators (weighted translations induced by irrational rotations) with sufficiently regular weights, and in \cite{MR1401688}, he further broadened these hyperinvariant subspace results to more general classes of weighted translations. In any case, all of these aforementioned results totally rely on the machinery of the functional calculus approach supplied by Wermer's/Atzmon's theorem.
	
	In contrast to the classical literature, our techniques completely bypasses Atzmon's theorem and its associated functional calculus machinery. Instead, we embed the problem into the framework of von Neumann algebras, leveraging the Haagerup--Schultz invariant subspace theorem alongside the theory of Brown measures. This operator-algebraic approach allows us to directly associate subsets of the spectrum $\sigma(T_{\phi,\varphi})$ with closed $T_{\phi,\varphi}$-hyperinvariant subspaces. In this way, we obtain a remarkably general result on the hyperinvariant subspaces of weighted translation operators. Hereunder, we state the main result of the article.
	
	\begin{theorem}\label{thm:main-theorem}
		Let $T_{\phi,\varphi} : L^2(\Omega,\mu) \to L^2(\Omega,\mu)$ be an ergodic weighted translation operator (with $\varphi$ invertible, measure-preserving and with measurable inverse) on a non-atomic finite positive measure space $(\Omega,\mu)$, where $\Omega$ is a compact metrizable space and $\mu$ a Borel measure (more generally, $(\Omega,\mu)$ a standard measure space, so that $L^2(\Omega,\mu)$ is separable), such that
		\[
		\int_\Omega \log|\phi| \,\mathrm{d}\mu > -\infty.
		\]
		Then, $T_{\phi,\varphi}$ acting on $L^2(\Omega,\mu)$ has non-trivial hyperinvariant subspaces.
	\end{theorem}
	
	Theorem~\ref{thm:bishop-operators} is an immediate special case of the preceding result, as $t \mapsto \{t+\alpha\}$ is ergodic on $[0,1)$ with respect to the Lebesgue measure for every irrational $\alpha$. Additionally, two remarks are in order regarding the hypotheses of Theorem \ref{thm:main-theorem}. First, as far as the invariant subspace problem is concerned, the ergodicity assumption on $\varphi$ is essentially without loss of generality: if $\varphi$ fails to be ergodic, then any $\varphi$-invariant measurable set $E \subseteq \Omega$ with $0 < \mu(E) < 1$ yields a non-trivial reducing subspace $L^2(E, \mu)$ for $T_{\phi,\varphi}$. Second, assuming $\phi$ is not identically zero a.e., the only case left open by the log-integrability condition is when $\int_\Omega \log|\phi|\,\mathrm{d}\mu = -\infty$ while
	\[
	\mu(\{\omega \in \Omega : \phi(\omega) = 0\}) = 0.
	\]
	Indeed, if $Z := \{\omega \in \Omega : \phi(\omega) = 0\}$ satisfies $0 < \mu(Z) < 1$, then $\overline{\ran(T_{\phi,\varphi})}$ is non-zero and contained in $L^2(\Omega \setminus Z) \subsetneq L^2(\Omega, \mu)$, so $\overline{\ran(T_{\phi,\varphi})}$ is immediately a non-trivial closed hyperinvariant subspace for $T_{\phi,\varphi}$.

Finally, the separability of $L^2(\Omega,\mu)$ assumed in Theorem~\ref{thm:main-theorem} is needed because our argument relies on reduction theory (direct integrals of separable Hilbert spaces), and the invertibility of $\varphi$ is needed so that $C_\varphi$ is unitary. Neither restriction affects Bishop operators, where $\Omega=[0,1)$ with the Lebesgue measure and $\varphi(t)=\{t+\alpha\}$ is invertible.

	The rest of this manuscript is organized as follows.  In Section~\ref{sec:preliminaries}, we review the spectral properties of ergodic weighted translation operators and recall the necessary background on $\mathrm{II}_1$-factors, Fuglede--Kadison determinants, Brown measures, the Haagerup--Schultz invariant subspace theorem, and decomposable operators on direct integrals. Section~\ref{sec:IIfactor-decomposable} is devoted to the construction of a $\mathrm{II}_1$-factor $\mathcal{R}$ of decomposable operators acting on the Bochner space $L^2([0,1), L^2(\Omega,\mu))$, together with its trace $\tau$. In Section~\ref{sec:lifted-operator-brown-measures}, we lift $T_{\phi,\varphi}$ to an operator $\mathcal{T}_{\phi,\varphi} \in \mathcal{R}$ and analyze its Brown measure $\mu_{\phi,\varphi}$, establishing its rotation invariance and establishing effective bounds for its support. Finally, in Section~\ref{sec:main-proof}, we apply the Haagerup--Schultz theorem to $\mathcal{T}_{\phi,\varphi}$ over angular sectors and disintegrate the resulting decomposable projection into fibers, proving that these fibers yield non-trivial closed hyperinvariant subspaces for $T_{\phi,\varphi}$ on a set of positive Lebesgue measure and thereby establishing Theorem~\ref{thm:main-theorem}.
	
	\section{Preliminaries}\label{sec:preliminaries}
	
	\subsection{Spectral properties of ergodic weighted translation operators} $\,$
	
	Given an infinite-dimensional complex Hilbert space $\mathcal{H}$, let $\mathcal{B}(\mathcal{H})$ denote the $C^*$-algebra of linear bounded operators acting on $\mathcal{H}$ with the standard $\sup$-norm ($I_\mathcal{H}$ and $0_\mathcal{H}$ will denote respectively the \emph{identity operator} and the \emph{zero operator} on $\mathcal{H}$). For any $T \in \mathcal{B}(\mathcal{H})$, the \emph{spectrum of $T$} is
	\[
		\sigma(T) := \{\lambda \in \mathbb{C} : T - \lambda I_\mathcal{H} \text{ is not invertible in } \mathcal{B}(\mathcal{H})\}.
	\]
	By \emph{Gelfand's formula},
	\begin{equation}\label{eq:gelfand-formula}
		r(T) = \lim_{n \to \infty} \|T^n\|^{1/n},
	\end{equation}
	where $r(T): = \max \{|\lambda| : \lambda \in \sigma(T)\}$ denotes the \emph{spectral radius of $T$}. A closed subspace $\mathcal{M} \subseteq \mathcal{H}$ is \emph{invariant for $T$} (or \emph{$T$-invariant}) if $T(\mathcal{M}) \subseteq \mathcal{M}$. This is equivalent to
	\begin{equation}\label{eq:invariant-condition}
		(I_\mathcal{H} - P_{\mathcal{M}}) T P_\mathcal{M} = 0_\mathcal{H}
	\end{equation}
	where $P_\mathcal{M} \in \mathcal{B}(\mathcal{H})$ is the projection onto $\mathcal{M}$. Furthermore, $\mathcal{M}$ is called \emph{hyperinvariant for $T$} (or \emph{$T$-hyperinvariant}) if $\mathcal{M}$ is an invariant subspace for every operator $A \in \mathcal{B}(\mathcal{H})$ in the \emph{commutant} $\{T\}'$ of $T$.
	
	Throughout the article, let $\Omega$ be a compact metrizable space, $\mathfrak{F}$ its Borel $\sigma$-algebra, and $\mu$ a non-atomic, non-zero finite positive Borel measure on $\Omega$. After normalizing $\mu$, we may assume that $(\Omega, \mathfrak{F}, \mu)$ is a probability space (for brevity, we will usually write $(\Omega, \mu)$ and omit $\mathfrak{F}$ from the notation). Throughout, we shall work on the space $L^2(\Omega, \mu)$ of $\mathbb{C}$-valued $(\Omega, \mathfrak{F}, \mu)$-measurable functions endowed with the norm
	\[
		\|f\|_{L^2(\Omega, \mu)} := \left(\int_\Omega |f(\omega)|^2\,\mathrm{d}\mu(\omega)\right)^{1/2},
	\]
	and the associated inner product
	\[
		\langle f,g \rangle_{L^2(\Omega, \mu)} = \int_\Omega f(\omega) \overline{g(\omega)} \,\mathrm{d}\mu(\omega).
	\]
	Under these hypotheses, $L^2(\Omega, \mu)$ is always an infinite-dimensional separable complex Hilbert space and the subspace $L^\infty(\Omega, \mu)$ of $\mu$-essentially bounded functions on $\Omega$ is dense.
	
	We now recall the notion of ergodicity:
	
	\begin{definition}[Ergodicity]
		An invertible measure-preserving transformation $\varphi : (\Omega, \mathfrak{F}, \mu) \to (\Omega, \mathfrak{F}, \mu)$ is called \emph{ergodic} if every $E \in \mathfrak{F}$ satisfying $\varphi^{-1}(E) = E$ has $\mu(E) = 0$ or $\mu(E) = 1$. Furthermore, $\varphi$ is called \emph{uniquely ergodic} if $\mu$ is the unique $\varphi$-invariant Borel probability measure on $\Omega$.
	\end{definition}
	
	Irrational translations modulo $1$ are uniquely ergodic with respect to the Lebesgue measure. The \emph{Birkhoff ergodic theorem} is a result in ergodic theory relating both the spacial and time averages for ergodic dynamical systems, namely: given an ergodic transformation $\varphi : (\Omega, \mathfrak{F}, \mu) \to (\Omega, \mathfrak{F}, \mu)$ on a probability space $(\Omega, \mu)$ and a function $\psi \in L^1(\Omega, \mu)$, then
	\begin{equation}\label{eq:ergodic}
		\lim_{n \to \infty} \frac{1}{n} \sum_{j =0}^{n-1} \psi(\varphi^j(\omega)) = \int_\Omega \psi\,\mathrm{d}\mu, \quad \text{for $\mu$-a.e. } \omega \in \Omega. 
	\end{equation}
	
	\begin{definition}[Ergodic weighted translation operator]
		An \emph{ergodic weighted translation operator} will be a weighted translation operator $T_{\phi, \varphi} = M_\phi C_\varphi$ such that $\varphi$ is ergodic.
	\end{definition}
	
	The spectral characterization of weighted translation operators was initiated by Parrott~\cite{MR2614859} and later refined by MacDonald~\cite{MR1058974} in the setting of uniquely ergodic transformations. We state it for later reference:
	
	\begin{theorem}[{\cite{MR2614859} and \cite{MR1058974}}]
		Let $T_{\phi,\varphi} : L^2(\Omega,\mu) \to L^2(\Omega,\mu)$ be an ergodic weighted translation operator on a non-atomic probability space $(\Omega,\mu)$. Then, $\sigma(T_{\phi, \varphi})$ is a single disk or an annulus centered at the origin (possibly degenerated) such that
		\[
			r(T_{\phi, \varphi}) \geq \exp\left(\int_\Omega \log|\phi|\, \mathrm{d}\mu\right).
		\]
		Furthermore, if $|\phi|$ is continuous $\mu$-a.e. and $\varphi$ is uniquely ergodic, then:
		\begin{enumerate}[label=\normalfont{(\roman*)}, itemsep=-4pt,topsep=-5pt]
			\item $\sigma(T_{\phi, \varphi}) = \left\{\lambda \in \mathbb{C} : |\lambda| \leq \exp\left(\int_\Omega \log|\phi|\, \mathrm{d}\mu\right)\right\}$ whenever $0 \in \mu$-$\mathrm{ess\,ran}(\phi)$.
			\item $\sigma(T_{\phi, \varphi}) = \left\{\lambda \in \mathbb{C} : |\lambda| = \exp\left(\int_\Omega \log|\phi|\, \mathrm{d}\mu\right)\right\}$ whenever $0 \notin \mu$-$\mathrm{ess\,ran}(\phi)$.
		\end{enumerate}
	\end{theorem}
	
	Observe that, in particular, the hypothesis $\int_\Omega \log|\phi|\,\mathrm{d}\mu > -\infty$ in Theorem~\ref{thm:main-theorem} rules out the quasinilpotent case $\sigma(T_{\phi, \varphi}) = \{0\}$. Indeed, since $r(T_{\phi, \varphi}) \ge \exp\!\left(\int_\Omega \log|\phi|\,\mathrm{d}\mu\right) > 0$, any quasinilpotent weighted translation operator necessarily satisfies $\int_\Omega \log|\phi|\,\mathrm{d}\mu = -\infty$; in our framework, this corresponds to the degenerate situation where the Brown measure of the associated operator collapses to the Dirac mass $\delta_0$, preventing the application of the Haagerup--Schultz theorem.

	\subsection{Von Neumann algebras, $\mathrm{II}_1$-factors and the Haagerup--Schultz theorem} $\,$
	
	Let $\mathcal{H}$ be an infinite-dimensional complex separable Hilbert space. Given a set $\mathcal{D} \subseteq \mathcal{B}(\mathcal{H})$, its \emph{commutant} is
	\[
	\mathcal{D}' := \{T \in \mathcal{B}(\mathcal{H}) : TS = ST \text{ for every } S \in \mathcal{D}\},
	\]
	while its \emph{bicommutant} is defined as $\mathcal{D}'' := (\mathcal{D}')'$. By definition, $\mathcal{D} \subseteq \mathcal{D}''$ and, if $\mathcal{D}_1 \subseteq \mathcal{D}_2$ then $\mathcal{D}_2' \subseteq \mathcal{D}_1'$. One of the most relevant results in $C^*$-algebras is \emph{von Neumann bicommutant theorem}: it shows that if $\mathcal{A}$ is a unital, self-adjoint $*$-subalgebra in $\mathcal{B}(\mathcal{H})$, then
	\[
	\overline{\mathcal{A}}^{\,\mathrm{WOT}} = \overline{\mathcal{A}}^{\,\mathrm{SOT}} = \mathcal{A}''
	\]
	A \emph{von Neumann algebra} is defined as any unital $*$-subalgebra $\mathcal{A} \subseteq \mathcal{B}(\mathcal{H})$ with $\mathcal{A} = \mathcal{A}''$. Accordingly, the von Neumann algebra generated by a self-adjoint set $\mathcal{D} \subseteq \mathcal{B}(\mathcal{H})$ is precisely its bicommutant $\mathcal{D}''$.
	
	\begin{definition}[Tracial state]\label{defi:tracial-state}
		A \emph{tracial state} on a von Neumann algebra $\mathcal{A} \subseteq \mathcal{B}(\mathcal{H})$ is a linear functional $\tau : \mathcal{A} \to \mathbb{C}$ such that:
		\begin{enumerate}[label=\normalfont{(\roman*)}, itemsep=-4pt,topsep=-5pt]
			\item\label{item:i:tracial-state} $\tau(T^* T) \geq 0$ for all $T \in \mathcal{A}$.
			\item\label{item:ii:tracial-state} $\tau(I_{\mathcal{H}}) = 1$.
			\item\label{item:iii:tracial-state} $\tau(TS) = \tau(ST)$ for all $S,T \in \mathcal{A}$.
		\end{enumerate}
		It is \emph{faithful} if $\tau(T^* T) = 0$ implies that $T = 0$. Additionally, $\tau$ is called \emph{normal} if it is $\mathrm{WOT}$-continuous on bounded sets.
	\end{definition}
	
	\begin{definition}[Factor and type-$\mathrm{II}_1$-factor]
		A \emph{factor} is a von Neumann algebra $\mathcal{A}$ with trivial \emph{center}, i.e. $\mathcal{A} \cap \mathcal{A}' = \mathbb{C} I_\mathcal{H}$. A \emph{$\mathrm{II}_1$-factor} is an infinite-dimensional factor $\mathcal{A}$ admitting a faithful normal tracial state. In that case, the state $\tau : \mathcal{A} \to \mathbb{C}$ is unique and is called the \emph{trace of $\mathcal{A}$}.
	\end{definition}
	
	Finally, we say that a closed subspace $\mathcal{M} \subseteq \mathcal{H}$ is \emph{affiliated} with a von Neumann algebra $\mathcal{A}$ if the projection $P_\mathcal{M} \in \mathcal{B}(\mathcal{H})$ onto $\mathcal{M}$ belongs to $\mathcal{A}$.

	Recall from \cite[Sect. 8]{MR859186} that given a $\mathrm{II}_1$-factor $\mathcal{R} \subseteq \mathcal{B}(\mathcal{H})$ with trace $\tau : \mathcal{R} \to \mathbb{C}$ and an operator $T \in \mathcal{R}$, the map $h \mapsto \tau(h(|T|))$ is a positive normalized linear functional on $C([0,\|T\|])$. Then, by the \emph{Riesz representation theorem}, there is a unique Borel probability measure $\nu_{|T|}$ on $[0,\|T\|]$, known as the \emph{distribution of $|T|$}, such that
	\[
	\tau(h(|T|)) = \int_0^{\|T\|} h(t) \,\mathrm{d}\nu_{|T|}(t), \quad \text{for all } h \in C([0,\|T\|]).
	\]
	The \emph{Fuglede-Kadison determinant} $\Delta : \mathcal{R} \to [0,+\infty)$ is given by
	\[
	\Delta(T) := \exp\left(\int_0^{\|T\|} \log(t)\,\mathrm{d}\nu_{|T|}(t)\right)
	\]
	with $\exp(-\infty) := 0$ and, clearly, it verifies $\Delta(cT) = |c|\Delta(T)$ for every $c \in \mathbb{C}\setminus\{0\}$ and $\Delta(U T U^*) = \Delta(T)$ for every unitary operator $U \in \mathcal{R}$. More generally, if $\theta : \mathcal{R} \to \mathcal{R}$ is a $\tau$-preserving $*$-automorphism (i.e. $\tau\circ\theta = \tau$), then $\theta(h(|T|)) = h(|\theta(T)|)$ for every $h \in C([0,\|T\|])$, so $\nu_{|\theta(T)|} = \nu_{|T|}$ and hence $\Delta(\theta(T)) = \Delta(T)$ for every $T \in \mathcal{R}$. Also recall from \cite{MR866489} that for fixed $T\in\mathcal{R}$, the function
	\[
	\lambda\mapsto \log\big(\Delta(T-\lambda I_\mathcal{H})\big)
	\]
	is subharmonic in $\mathbb{C}$, and its Laplacian
	\begin{equation}\label{eq:brown-measure-equation}
	\mathrm{d}\mu_T(\lambda_1+ i\lambda_2):= \frac{1}{2\pi}\nabla^2 \log\Big(\Delta\big(T-(\lambda_1+i\lambda_2)I_\mathcal{H}\big)\Big)\,\mathrm{d}\lambda_1\,\mathrm{d}\lambda_2,
	\end{equation}
	taken in the distribution sense, defines a probability measure $\mu_T$ on
	$\mathbb{C}$, the \emph{Brown measure of $T$}, with $\supp(\mu_T)\subseteq \sigma(T)$ which verifies
	\begin{equation}\label{eq:brown-measure-and-fuglede-kadison}
		\log\big(\Delta(T - \lambda I_\mathcal{H})\big) = \int_\mathbb{C} \log |z - \lambda| \, \mathrm{d}\mu_T(z), \quad \text{for every } \lambda \in \mathbb{C}.
	\end{equation}
	Note that if $T\in\mathcal{R}$ is normal, then $\mu_T=\tau\circ E_T$, where $E_T$ is the projection valued measure on $\mathbb{C}$ in the spectral resolution of $T$:
	\[
	T=\int_{\sigma(T)}\lambda\,\mathrm{d} E_T(\lambda).
	\]
	
	In 2009, Uffe Haagerup and Hanne Schultz made a remarkable advance on the invariant subspace problem relative to a type $\mathrm{II}_1$-factor (\cite{MR2511586}). They proved that if the Brown measure $\mu_T$ of an operator $T$ in a type $\mathrm{II}_1$-factor is not concentrated in a singleton, the operator $T$ has a non-trivial closed hyperinvariant subspace $\mathcal{M}$ affiliated with $\mathcal{R}$. We stress that here, and throughout the article, \emph{hyperinvariant} is understood with respect to the \emph{full} commutant $\{T\}' \subseteq \mathcal{B}(\mathcal{H})$, and not merely with respect to the relative commutant $\{T\}' \cap \mathcal{R}$; this is precisely the notion of hyperinvariance used in \cite[Thm. 1.1]{MR2511586}.

	\begin{theorem}[{\cite[Theorem 1.1]{MR2511586}}]\label{thm:haagerup-schultz-inv-subs} Let $\mathcal{R}\subseteq \mathcal{B}(\mathcal{H})$ be a $\mathrm{II}_1$-factor with tracial state $\tau$. Then, for every $T\in\mathcal{R}$ and every Borel set $B\subseteq \mathbb{C}$ there is a largest closed, $T$-invariant subspace, $\mathcal{M} := \mathcal{M}_T(B)$, affiliated with $\mathcal{R}$, such that the Brown measure of $T|_\mathcal{M}$, $\mu_{T|_\mathcal{M}}$, is concentrated on $B$.\footnote{If $\mathcal{M} = \{0\}$, then we define $\mu_{T|_\mathcal{M}}:=0$. If $\mathcal{M} \neq \{0\}$,  then $\mu_{T|_\mathcal{M}}$ is computed relative to the $\mathrm{II}_1$-factor $P\mathcal{R} P$, where $P\in\mathcal{R}$ denotes the projection onto $\mathcal{M}$.} Moreover, $\mathcal{M}$ is hyperinvariant for $T$ (i.e., $S\mathcal{M} \subseteq \mathcal{M}$ for every $S \in \mathcal{B}(\mathcal{H})$ commuting with $T$), and if $P=P_T(B)\in\mathcal{R}$ denotes the projection onto $\mathcal{M}$, then
		\begin{enumerate}[label=\normalfont{(\roman*)}, itemsep=-4pt,topsep=-5pt]
			\item $\tau(P)=\mu_T(B)$,
			\item the Brown measure of $P^\bot TP^\bot$, considered as an
			element of $P^\bot \mathcal{R} P^\bot$, is concentrated on $\mathbb{C}\setminus B$.
		\end{enumerate}
	\end{theorem}

	\begin{remark}\label{rem:HS-full-commutant}
		The hyperinvariance in Theorem~\ref{thm:haagerup-schultz-inv-subs} means that $S(\mathcal{M}_T(B)) \subseteq \mathcal{M}_T(B)$ for \emph{every} $S \in \mathcal{B}(\mathcal{H})$ with $ST = TS$, whether or not $S$ belongs to $\mathcal{R}$. This is essential for our purposes: in Section~\ref{sec:main-proof} we apply it to operators of the form $\iota(A)$ with $A \in \{T_{\phi,\varphi}\}'$, which commute with the lifted operator $\mathcal{T}_{\phi,\varphi}$ but which in general do \emph{not} belong to $\mathcal{R}$ (they need not commute with the operators $\mathcal{W}_g \in \mathcal{R}'$). That the full commutant is allowed can be seen directly from the local spectral description of these subspaces obtained in \cite{MR2511586}: for a closed disk $B = \overline{B(\lambda, r)}$,
		\[
		\mathcal{M}_T(B) = \Big\{\xi \in \mathcal{H} : \text{there exist } \xi_n \in \mathcal{H} \text{ with } \xi_n \to \xi \text{ and } \limsup_{n\to\infty} \|(T-\lambda I_\mathcal{H})^n \xi_n\|^{1/n} \leq r\Big\},
		\]
		and the right-hand side is clearly invariant under every $S \in \mathcal{B}(\mathcal{H})$ commuting with $T$ (take $S\xi_n \to S\xi$ and use $\|(T-\lambda I_\mathcal{H})^n S\xi_n\| \leq \|S\|\,\|(T-\lambda I_\mathcal{H})^n \xi_n\|$). The case of a general Borel set $B$ is reduced in \cite{MR2511586} to this one, and the hyperinvariance obtained there is again with respect to all of $\{T\}' \subseteq \mathcal{B}(\mathcal{H})$.
	\end{remark}

	In this article, we work with a concrete realization of a \emph{measurable field of Hilbert spaces}. Recall that, given a $\sigma$-finite measure space $(\mathfrak{U},\nu)$ and a measurable field of separable Hilbert spaces $s \mapsto \mathcal{H}_s$, the \emph{direct integral} of these spaces forms a new Hilbert space denoted by
	\[
	\mathcal{H} = \int_\mathfrak{U}^\oplus \mathcal{H}_s \, \mathrm{d}\nu(s).
	\]
	Elements of $\mathcal{H}$ are the square-integrable \emph{measurable vector fields} $s \mapsto \Xi(s)$, where $\Xi(s) \in \mathcal{H}_s$ for $\nu$-a.e. $s \in \mathfrak{U}$. In our construction, we will work with the \emph{Bochner space} $L^2([0,1), L^2(\Omega, \mu))$, which corresponds to the direct integral over $\big([0,1),\mathcal{L}\big)$ equipped with the constant field of Hilbert spaces $\mathcal{H}_s \equiv L^2(\Omega, \mu)$ for all $s \in [0,1)$. We refer to the manuscripts \cite{MR1468229, MR859186, MR548728} and the seminal article by von Neumann \cite{MR29101} for the basic notions in reduction theory.
	
	We now recall the definition of \emph{decomposable operators} in this context (not to be confused with the notion of \emph{decomposable operators} in the sense of Colojoar\u{a} and Foia\c{s}, see \cite{MR1747914}):
	
	\begin{definition}[Decomposable operators]
		Let $s \mapsto \mathcal{H}_s$ be a measurable field of separable Hilbert spaces over a $\sigma$-finite measure space $(\mathfrak{U}, \nu)$ and $\mathcal{H} = \int_\mathfrak{U}^\oplus \mathcal{H}_s \, \mathrm{d}\nu(s)$. A bounded linear operator $T \in \mathcal{B}(\mathcal{H})$ is \emph{decomposable} if there exists a \emph{bounded measurable field} of bounded operators $s \mapsto T_s \in \mathcal{B}(\mathcal{H}_s)$ such that $T$ acts pointwise on the direct integral:
		\[
		(T\Xi)(s) = T_s (\Xi(s)) \quad \text{for } \nu\text{-a.e. } s \in \mathfrak{U}
		\]
		In this case, we write this decomposable operator as $T = \int_{\mathfrak{U}}^\oplus T_s \, \mathrm{d}\nu(s)$ and we say that $T$ is \emph{represented} by $s \mapsto T_s$ ($s \in \mathfrak{U}$).
	\end{definition}
	
	The set of all decomposable operators acting on $\mathcal{H} = \int_\mathfrak{U}^\oplus \mathcal{H}_s \, \mathrm{d}\nu(s)$ forms a von Neumann algebra in $\mathcal{B}(\mathcal{H})$. To understand its structural role, consider the abelian algebra of diagonalizable operators (i.e., the operators $D_h : \mathcal{H} \to \mathcal{H}$ formed by multiplying vectors by a scalar-valued function $h \in L^\infty(\mathfrak{U}, \nu)$).   A fundamental theorem in reduction theory states that the algebra of all decomposable operators is exactly the commutant of the algebra of diagonalizable operators:
	
	\begin{theorem}[see, for instance, {\cite[Ch. IV, Thm. 7.10]{MR548728}}]\label{thm:decomposable-commutant}
		Let $s \mapsto \mathcal{H}_s$ be a measurable field of separable Hilbert spaces over a $\sigma$-finite measure space $(\mathfrak{U}, \nu)$ and $\mathcal{H} = \int_\mathfrak{U}^\oplus \mathcal{H}_s \, \mathrm{d}\nu(s)$. An operator $T \in \mathcal{B}(\mathcal{H})$ is decomposable if and only if $TD_h = D_h T$ for all $h \in L^\infty(\mathfrak{U}, \nu)$.
	\end{theorem}
	
	Below, we enumerate several standard properties of decomposable operators which will be explicitely used along the article:
	
	\begin{proposition}[{\cite{MR859186}}]\label{prop:decomposable-ops-properties}
		Let $s \mapsto \mathcal{H}_s$ be a measurable field of separable Hilbert spaces over a $\sigma$-finite measure space $(\mathfrak{U}, \nu)$ and $\mathcal{H} = \int_\mathfrak{U}^\oplus \mathcal{H}_s \, \mathrm{d}\nu(s)$.
		\begin{enumerate}[label=\normalfont{(\roman*)}, itemsep=-4pt,topsep=-5pt]
			\item\label{item1:prop:decomposable-ops-properties} Let $s \mapsto A_s$ and $s \mapsto B_s$ be two bounded measurable fields representing the same operator $T  \in \mathcal{B}(\mathcal{H})$. Then, $A_s = B_s$ for $\nu$-a.e. $s \in \mathfrak{U}$.
			\item\label{item2:prop:decomposable-ops-properties} Let $A,B \in \mathcal{B}(\mathcal{H})$ be decomposable operators represented by the bounded measurable fields $s \mapsto A_s$ and $s \mapsto B_s$. Then $A + B$, $AB$ and $A^*$ are decomposable operators represented respectively by $s \mapsto (A_s + B_s)$, $s \mapsto A_s B_s$ and $s \mapsto A_s^*$. In particular:
			\begin{enumerate}[label=\normalfont{(\alph*)}, itemsep=-4pt,topsep=-5pt]
				\item $A = 0_\mathcal{H}$ if and only if $A_s = 0_{\mathcal{H}_s}$ for $\nu$-a.e. $s \in \mathfrak{U}$.
				\item $A$ is a decomposable projection if and only if $A_s$  is a projection in $\mathcal{H}_s$ for $\nu$-a.e. $s \in \mathfrak{U}$.
			\end{enumerate}
		\end{enumerate}
	\end{proposition}

	\section{A $\mathrm{II}_1$-factor of decomposable operators}\label{sec:IIfactor-decomposable}
	
	Hereinafter, we will work on the space $\mathcal{H} := L^2\left([0,1), L^2(\Omega,\mu)\right)$, i.e. the \emph{Bochner space} of (equivalence classes of) weakly measurable functions $\Xi : [0,1) \to L^2(\Omega,\mu)$ with norm:
	\[
	\|\Xi\|_{\mathcal{H}} := \left(\int_0^1 \|\Xi(s)\|_{L^2(\Omega,\mu)}^2\, \mathrm{d}s\right)^{1/2}.
	\]
	With the associated inner product
	\[
	\langle\Xi, \Theta\rangle_{\mathcal{H}} := \int_0^1 \langle\Xi(s), \Theta(s)\rangle_{L^2(\Omega,\mu)} \, \mathrm{d}s,
	\]
	it is a standard fact that $\mathcal{H}$ is a Hilbert space. Moreover, since $L^2(\Omega,\mu)$ is separable, by \emph{Pettis' measurability theorem} (see, for instance, \cite[Ch.II, Thm. 1.2]{MR453964}), weak and strong measurability coincide. We will use constantly the notation $\Xi(s,\omega) :=(\Xi(s))(\omega)$ to identify $\mathcal{H}$ with $L^2([0,1)\times \Omega, \mathrm{d}s \mathrm{d}\mu)$.
	
	Given an orthonormal basis $\{v_k\}_{k \in \mathbb{Z}}$ of $L^2(\Omega,\mu)$, the set of functions
	\[
	\mathcal{E}_{j,k}(s,\omega): = e^{2\pi i js}v_k(\omega)
	\]
	forms an orthonormal basis of $\mathcal{H}$: indeed, if $\Xi$ is orthogonal with respect to every $\{\mathcal{E}_{j,k}\}_{j,k \in \mathbb{Z}}$, then
	\[
	0 = \langle\Xi, \mathcal{E}_{j,k}\rangle_{\mathcal{H}} =  \int_0^1 e^{-2\pi i j s}\langle\Xi(s), v_k\rangle_{L^2(\Omega,\mu)}   \, \mathrm{d}s,
	\]
	for all $j,k \in \mathbb{Z}$. Hence, the function $s \mapsto \langle\Xi(s), v_k\rangle_{L^2(\Omega,\mu)}$ has vanishing Fourier coefficients for each $k \in \mathbb{Z}$, and therefore $\langle\Xi(s), v_k\rangle_{L^2(\Omega, \mu)} = 0$ a.e. $s \in [0,1)$ for any $k \in \mathbb{Z}$. This implies that $\Xi = 0$.  Observe also that, using the Fourier expansion in $[0,1)$, any $\Xi \in \mathcal{H}$ can be written as
	\[
	\Xi(s) = \sum_{n \in \mathbb{Z}} \xi_n e^{2\pi i ns},
	\]
	where $\{\xi_n\}_{n \in \mathbb{Z}}$ is the sequence in $L^2(\Omega,\mu)$ given by
	\[
	\xi_n := \int_0^1 \Xi(s) e^{-2\pi i ns} \, \mathrm{d}s
	\]
	and, clearly, it is verified that $\|\Xi\|_\mathcal{H}^2 = \sum_{n \in \mathbb{Z}} \|\xi_n\|_{L^2(\Omega, \mu)}^2$.

	Our main tool for embedding $\mathcal{B}(L^2(\Omega,\mu))$ into $\mathcal{B}(\mathcal{H})$ is the following canonical representation:
	
	\begin{definition}[$\iota$ embedding]
		We define the mapping $\iota : \mathcal{B}(L^2(\Omega,\mu)) \to \mathcal{B}(\mathcal{H})$ by
		\[
		(\iota(A)\Xi)(s) := A(\Xi(s)) \qquad \text{for every } \Xi \in \mathcal{H} \text{ and a.e. } s \in [0,1).
		\]
	\end{definition}
	
	It is straightforward to check that $\iota$ is a well-defined isometric  unital $*$-homomorphism. Additionally, we will extensively use the following four auxiliary operators:
	
	\begin{definition}[$D_h$, $\Upsilon_\varphi$, $\pi(g)$ and $\mathcal{W}_g$ operators]
		We define the following linear bounded operators acting on $\mathcal{H}$:
		\begin{enumerate}[label=\normalfont{(\roman*)}, itemsep=-4pt,topsep=-5pt]
			\item For arbitrary $h \in L^\infty[0,1)$, the \emph{diagonalizable operator} $D_h$ is given by:
			\[
			\begin{aligned}
				D_h : \mathcal{H} & \longrightarrow \mathcal{H} \\
				\Xi & \longmapsto (D_h \Xi)(s):= h(s) \cdot \Xi(s)
			\end{aligned}
			\]
			\item The unitary operator $\Upsilon_\varphi$ is:
			\[
			\begin{aligned}
				\Upsilon_\varphi :  \mathcal{H} & \longrightarrow \mathcal{H} \\
				\Xi & \longmapsto (\Upsilon_\varphi \Xi)(s) := e^{2\pi i s} \cdot C_\varphi (\Xi(s)).
			\end{aligned}
			\]
			\item Given any $g \in L^\infty(\Omega, \mu)$, the \emph{embedded multiplication operator} is $\pi(g) := \iota(M_g)$.
			\item For arbitrary $g \in L^\infty(\Omega, \mu)$, the \emph{$\varphi$-twisted Fourier multiplier $\mathcal{W}_g$} is defined as:
			\[
			(\mathcal{W}_g \Xi)(s) :=  \sum_{n \in \mathbb{Z}} (C_\varphi^n(g)\xi_n) e^{2\pi i ns},
			\]
			where $\{\xi_n\}_{n \in \mathbb{Z}} \subset L^2(\Omega, \mu)$ denote the Fourier coefficients of $\Xi$.
		\end{enumerate}
	\end{definition}
	
	With these operators at hand, we now introduce the von Neumann algebra $\mathcal{R}$ in which we will work during the rest of the article, together with its candidate tracial state.
	
	\begin{definition}\label{defi:Rfactor}
		We define
		\[
		\mathcal{R} := \Big(\{\pi(g) : g \in L^\infty(\Omega,\mu)\} \cup \{\Upsilon_\varphi,\Upsilon_\varphi^*\}\Big)''
		\]
		and $\tau: \mathcal{R} \to \mathbb{C}$ given by $\tau(T) := \langle T \bm{1},\bm{1}\rangle_{\mathcal{H}}$, where $\bm{1}(s,\omega) = 1$ for every $(s,\omega) \in [0,1)\times \Omega$.
	\end{definition}
	
	The following proposition summarizes the main properties of these operators in relation to the von Neumann algebra $\mathcal{R}$. Although hypotheses such as the ergodicity of $\varphi$ and the measure-theoretic properties of $(\Omega, \mu)$ can be relaxed, we state it within our standing framework.
	
	\begin{proposition}\label{prop:operators-properties-R}
		Let $\Omega$ be a compact metrizable space, $\mu$ a non-atomic Borel probability measure on $\Omega$, and $\varphi : \Omega \to \Omega$ an ergodic, invertible measure-preserving transformation. Then, the following properties hold:
		\begin{enumerate}[label=\normalfont{(\roman*)}, itemsep=-4pt,topsep=-5pt]
			\item\label{itemi:prop:operators-properties-R} Every operator of the form $\iota(A)$, where $A \in \mathcal{B}(L^2(\Omega, \mu))$, commutes with $D_h$ for any $h \in L^\infty[0,1)$. Moreover, $g \mapsto \pi(g)$ is an injective unital $*$-homomorphism from $L^\infty(\Omega,\mu)$ into $\mathcal{R}$.
			\item\label{itemii:prop:operators-properties-R} For every $h \in L^\infty[0,1)$, the diagonal operator $D_h$ belongs to $\mathcal{R}'$. Consequently, every operator $T \in \mathcal{R}$ is decomposable in $\mathcal{H}$.
			\item\label{itemiii:prop:operators-properties-R} For every $g \in L^\infty(\Omega,\mu)$, the $\varphi$-twisted Fourier multiplier $\mathcal{W}_g$ belongs to $\mathcal{R}'$.
			\item\label{itemiv:prop:operators-properties-R} For every $g \in L^\infty(\Omega,\mu)$ and $k \in \mathbb{Z}$, the covariance relation
			\[
			\Upsilon_\varphi^k \pi(g) \Upsilon_\varphi^{-k} = \pi(C_\varphi^k(g))
			\]
			holds.
			\item\label{itemv:prop:operators-properties-R} Let $e_k(s) := e^{2\pi i k s}$. Then, $\Upsilon_\varphi^k \bm{1} = D_{e_k} \bm{1}$ for all $k \in \mathbb{Z}$, and $\pi(g)\bm{1} = \mathcal{W}_g \bm{1}$ for each $g \in L^\infty(\Omega,\mu)$. Furthermore, $\bm{1}$ is cyclic for both $\mathcal{R}$ and $\mathcal{R}'$ (and hence $\bm{1}$ is separating for $\mathcal{R}$).
		\end{enumerate}
	\end{proposition}
	
	\begin{proof}$\,$
		\begin{enumerate}[label=\normalfont{(\roman*)}, itemsep=-4pt,topsep=-5pt]
			\item Given any $A \in \mathcal{B}(L^2(\Omega,\mu))$, $h \in L^\infty[0,1)$, and $\Xi \in \mathcal{H}$, we have
			\[
				\big(\iota(A) D_h \Xi\big)(s) = A\big(h(s)\Xi(s)\big) = h(s) A(\Xi(s))  = \big(D_h \iota(A)\Xi\big)(s)
			\]
			for a.e. $s \in [0,1)$. Now, since $g \mapsto M_g$ is an injective unital $*$-homomorphism from $L^\infty(\Omega, \mu)$ into $\mathcal{B}(L^2(\Omega, \mu))$, a composition with $\iota$ yields that $g \mapsto \pi(g)$ is also an injective unital $*$-homomorphism from $L^\infty(\Omega,\mu)$ into $\mathcal{R}$.
			
			\item By \ref{itemi:prop:operators-properties-R}, $D_h$ commutes with $\pi(g)$ for every $g \in L^\infty(\Omega,\mu)$. Furthermore, for any $\Xi \in \mathcal{H}$ and a.e.\ $s \in [0,1)$,
			\[
			(D_h \Upsilon_\varphi \Xi)(s) = h(s) e^{2\pi i s} C_\varphi(\Xi(s)) = (\Upsilon_\varphi D_h \Xi)(s).
			\]
			Replacing $h$ with $\overline{h}$ and taking adjoints shows that $D_h$ also commutes with $\Upsilon_\varphi^*$. Hence $D_h \in \mathcal{R}'$, and every $T \in \mathcal{R}$ is decomposable by Theorem~\ref{thm:decomposable-commutant}.
			
			\item For any $f \in L^\infty(\Omega,\mu)$, multiplication by $f$ commutes with multiplication by $C_\varphi^n(g)$ for each $n \in \mathbb{Z}$, so $\mathcal{W}_g \pi(f) = \pi(f)\mathcal{W}_g$. Since $(\Upsilon_\varphi \Xi)(s) = \sum_{n \in \mathbb{Z}} C_\varphi(\xi_n) e^{2\pi i (n+1)s}$ and $C_\varphi(C_\varphi^n(g)\xi_n) = C_\varphi^{n+1}(g) C_\varphi(\xi_n)$, we have
			\[
			(\Upsilon_\varphi \mathcal{W}_g \Xi)(s) = \sum_{n \in \mathbb{Z}} \big(C_\varphi^{n+1}(g) C_\varphi(\xi_n)\big) e^{2\pi i (n+1)s} = (\mathcal{W}_g \Upsilon_\varphi \Xi)(s).
			\]
			Since $\mathcal{W}_g^* = \mathcal{W}_{\overline{g}}$, taking adjoints yields $\mathcal{W}_g \Upsilon_\varphi^* = \Upsilon_\varphi^* \mathcal{W}_g$, and therefore $\mathcal{W}_g \in \mathcal{R}'$.
			
			\item For every $\Xi \in \mathcal{H}$ and a.e.\ $s \in [0,1)$,
			\[
			\begin{aligned}
				\big(\Upsilon_\varphi^k \pi(g) \Upsilon_\varphi^{-k} \Xi\big)(s) & = e^{2\pi i k s} C_\varphi^k\big(g \cdot e^{-2\pi i k s} C_\varphi^{-k}(\Xi(s))\big)\\ & = C_\varphi^k(g)\Xi(s) = \big(\pi( C_\varphi^k(g))\Xi\big)(s).
			\end{aligned}
			\]
			
			\item The identities $\Upsilon_\varphi^k \bm{1} = D_{e_k} \bm{1}$ and $\pi(g)\bm{1} = \mathcal{W}_g \bm{1}$ follow immediately from the definitions. Taking the orthonormal basis $\{v_k\}_{k \in \mathbb{Z}}$ of $L^2(\Omega,\mu)$, observe that
			\[
				\mathcal{E}_{j,k} = \pi(v_k) \Upsilon_\varphi^j \bm{1}, \quad \text{for all } j,k \in \mathbb{Z}.
			\]
			This yields $\{\mathcal{E}_{j,k}\}_{j,k\in\mathbb{Z}} \subseteq  \mathcal{R}\bm{1}$ and so, $\mathcal{R}\bm{1}$ is a dense linear manifold within $\mathcal{H}$. Likewise, by \ref{itemii:prop:operators-properties-R} and \ref{itemiii:prop:operators-properties-R}, $\mathcal{R}'\bm{1}$ contains the linear span of all functions of the form:
			\[
			(D_{e_k} \mathcal{W}_g \bm{1})(s,\omega) = e^{2\pi i k s} g(\omega), \quad \text{for all } k \in \mathbb{Z} \text{ and } g \in L^\infty(\Omega,\mu).
			\]
			Because $L^\infty(\Omega,\mu)$ is dense in $L^2(\Omega, \mu)$, this linear span is dense in $L^2\big([0,1) \times \Omega, \mathrm{d}s \mathrm{d}\mu\big) = \mathcal{H}$. Therefore, $\overline{\mathcal{R}'\bm{1}} = \mathcal{H}$, meaning $\bm{1}$ is cyclic for $\mathcal{R}'$.\qedhere
		\end{enumerate}
	\end{proof}
	
	Our next results proves that $\mathcal{R}$ is a $\mathrm{II}_1$-factor whose tracial state is precisely $\tau$.
	
	\begin{theorem}\label{thm:II1factor-and-tracial-state-Tgeneral}
		$\mathcal{R}$ is a $\mathrm{II}_1$-factor in $\mathcal{B}(\mathcal{H})$ and $\tau$ is its tracial state. Moreover,
		\begin{equation}\label{eq:tracial_state_generators-Tgeneral}
			\tau\left(\pi(g)\Upsilon_\varphi^k\right) = \delta_{0,k}\int_\Omega g(\omega)\,\mathrm{d}\mu
		\end{equation}
		for every $g \in L^\infty(\Omega,\mu)$ and $k \in \mathbb{Z}$ (where $\delta_{i,j}$ denotes the \emph{Kronecker delta}).
	\end{theorem}
	
	\begin{proof}
		First, we begin the proof by showing that $\tau$ is a faithful normal tracial state on $\mathcal{R}$. Using \ref{itemv:prop:operators-properties-R}, we have that $(\pi(g)\Upsilon_\varphi^k\bm{1})(s,\omega) = g(\omega) e^{2\pi i ks}$. Then,
		\[
		\begin{aligned}
			\tau\left(\pi(g)\Upsilon_\varphi^k\right) &  = \big\langle \pi(g)\Upsilon_\varphi^k\bm{1},\bm{1}\big\rangle_{\mathcal{H}}  = \int_0^1 \big\langle(\pi(g)\Upsilon_\varphi^k\bm{1})(s),\bm{1}(s)\big\rangle_{L^2(\Omega,\mu)} \,\mathrm{d}s \\
			& = \int_0^1 \int_\Omega e^{2\pi i k s} g(\omega) \,\mathrm{d}s \mathrm{d}\mu =  \delta_{0,k}\int_\Omega g(\omega)\,\mathrm{d}\mu
		\end{aligned}
		\]
		and \eqref{eq:tracial_state_generators-Tgeneral} is proved. At this point, consider
		\[
		\mathcal{R}_0 := \mathrm{span}\left\{\pi(g)\Upsilon_\varphi^k : g \in L^\infty(\Omega, \mu) \text{ and } k \in \mathbb{Z}\right\}.
		\]
		A straightforward computation shows that
		\begin{equation}\label{eq:R0_transforms-Tgeneral}
			\pi(g) \Upsilon_\varphi^k \pi(h) \Upsilon_\varphi^j = \pi(g\cdot (C_\varphi^k(h)))\Upsilon_\varphi^{j+k} \quad \text{and} \quad \left(\pi(g)\Upsilon_\varphi^k\right)^* = \pi(C_\varphi^{-k}(\overline{g}))\Upsilon_\varphi^{-k}.
		\end{equation}
		Thus, $\mathcal{R}_0$ is a unital $*$-algebra containing $\{\pi(g) : g \in L^\infty(\Omega,\mu)\} \cup \{\Upsilon_\varphi,\Upsilon_\varphi^*\}$. So, a direct application of von Neumann's bicommutant theorem yields
		\[
			\overline{\mathcal{R}_0}^{\mathrm{WOT}} = \mathcal{R}
		\]
		Now, we shall prove that $\tau$ meets the tracial state properties over $\mathcal{R}_0$. For now, it suffices to verify only the commutativity invariance (see Definition \ref{defi:tracial-state}), \ref{item:iii:tracial-state}) (below we will check the remaining properties). By \eqref{eq:tracial_state_generators-Tgeneral} and the left-hand identity in \eqref{eq:R0_transforms-Tgeneral} we deduce:
		\[
		\begin{aligned}
			\tau\left(\pi(g) \Upsilon_\varphi^k \pi(h) \Upsilon_\varphi^j\right) & = \tau\left(\pi(g\cdot (C_\varphi^k(h)))\Upsilon_\varphi^{j+k}\right) = \delta_{0,j+k}\int_\Omega g(\omega) \cdot C_\varphi^k(h)(\omega)\,\mathrm{d}\mu, \\
			\tau\left(\pi(h) \Upsilon_\varphi^j \pi(g) \Upsilon_\varphi^k\right) & = \tau\left(\pi(h\cdot (C_\varphi^k(g)))\Upsilon_\varphi^{j+k}\right) = \delta_{0,j+k}\int_\Omega h(\omega) \cdot C_\varphi^j(g)(\omega)\,\mathrm{d}\mu.
		\end{aligned}
		\]
		If $j \neq -k$, both terms are zero, whereas if $j = -k$ they agree because the transformation $\varphi : \Omega \to \Omega$ preserves the measure $\mu$. Extending by linearity, we deduce that $\tau(ST) = \tau(TS)$ for every $S,T \in \mathcal{R}_0$. Then, by the $\mathrm{WOT}$-density of $\mathcal{R}_0$, we can extend the commutativity invariance of $\tau$ to $\mathcal{R}$. To do so, for fixed $S \in \mathcal{R}_0$, the mappings
		\[
		\begin{aligned}
			\gamma_1 : \mathcal{R} &\longrightarrow \mathbb{C} \\
			T & \longmapsto \tau(ST) = \langle T \bm{1}, S^*\bm{1} \rangle_{\mathcal{H}}
		\end{aligned}\qquad\qquad
		\begin{aligned}
			\gamma_2 : \mathcal{R} &\longrightarrow \mathbb{C} \\
			T & \longmapsto \tau(TS) =\langle T S \bm{1}, \bm{1} \rangle_{\mathcal{H}}
		\end{aligned}
		\]
		are $\mathrm{WOT}$-continuous on $\mathcal{R}$ and coincide on $\mathcal{R}_0$. Then, since $\overline{\mathcal{R}_0}^{\mathrm{WOT}} = \mathcal{R}$, we conclude that $\tau(ST) = \tau(TS)$ for every $S \in \mathcal{R}_0$ and every $T \in \mathcal{R}$. To remove the restriction on $S$, fix now $T \in \mathcal{R}$ and consider the mappings $S \mapsto \tau(ST) = \langle S\,(T\bm{1}), \bm{1}\rangle_{\mathcal{H}}$ and $S \mapsto \tau(TS) = \langle S \bm{1}, T^*\bm{1}\rangle_{\mathcal{H}}$, which are again $\mathrm{WOT}$-continuous on $\mathcal{R}$ and, by the previous step, coincide on $\mathcal{R}_0$. A second application of the $\mathrm{WOT}$-density of $\mathcal{R}_0$ yields $\tau(ST) = \tau(TS)$ for all $S, T \in \mathcal{R}$. Positivity is trivial
		\[
		\tau(S^* S) = \langle S^*S\bm{1}, \bm{1}\rangle_{\mathcal{H}} = \|S\bm{1}\|_{\mathcal{H}}^2 \geq 0,
		\]
		and $\tau(I_\mathcal{H}) = \|\bm{1}\|^2_{\mathcal{H}} = 1$. Normality of $\tau$ follows immediately as $\tau(S) =  \langle S\bm{1},\bm{1} \rangle_{\mathcal{H}}$ is a vector functional. Finally, to check that $\tau$ is faithful, recall that \ref{itemv:prop:operators-properties-R} ensures that $\bm{1}$ is cyclic for both $\mathcal{R}$ and $\mathcal{R}'$. Consequently, if $S\bm{1} = 0$ for some $S \in \mathcal{R}$, then $ST\bm{1} = TS\bm{1} = 0$ for every $T \in \mathcal{R}'$, so $S$ vanishes on a dense subspace of $\mathcal{H}$ which yields $S = 0$. Then, it is already proved that $\tau$ is a faithful normal tracial state on $\mathcal{R}$.
		
		To conclude the proof, we must confirm that $\mathcal{R}$ is a $\mathrm{II}_1$ factor in $\mathcal{B}(\mathcal{H})$. First, observe that $\mathcal{R}$ is infinite-dimensional because the mapping
		\[
		\begin{aligned}
			L^\infty(\Omega, \mu) & \longrightarrow \mathcal{R} \\
			g & \longmapsto \pi(g)
		\end{aligned}
		\]
		is injective by \ref{itemi:prop:operators-properties-R}. Then, it remains to show that the center of $\mathcal{R}$ is trivial, i.e. $\mathcal{R} \cap \mathcal{R}' = \mathbb{C} I_\mathcal{H}$. Pick any $T \in \mathcal{R} \cap \mathcal{R}'$ and let
		\[
			\Psi(s) := (T\bm{1})(s) = \sum_{n \in \mathbb{Z}} \psi_n e^{2\pi i ns},
		\]
		where $\{\psi_n\}_{n \in \mathbb{Z}} \subset L^2(\Omega, \mu)$ denote its Fourier coefficients. To this end, we first show that $\Psi$ does not depend on $s$. Since $T$ belongs to $\mathcal{R} \cap \mathcal{R}'$, it commutes with $\Upsilon_\varphi \in \mathcal{R}$ and $D_{e_1} \in \mathcal{R}'$ simultaneously. Then,
		\[
			(\Upsilon_\varphi \Psi)(s) = \Upsilon_\varphi\left(\sum_{n \in \mathbb{Z}} \psi_n e^{2\pi i n s}\right) = \sum_{n \in \mathbb{Z}} \Upsilon_\varphi\big(\psi_n e^{2\pi i n s}\big) = \sum_{n \in \mathbb{Z}} C_\varphi(\psi_n) e^{2\pi i (n+1) s}
		\]
		and, using \ref{itemv:prop:operators-properties-R},
		\[
			(\Upsilon_\varphi \Psi)(s) = (T \Upsilon_\varphi \bm{1})(s) = (T D_{e_1} \bm{1})(s) = (D_{e_1}T\bm{1})(s) = e^{2\pi i s} \Psi(s) = \sum_{n \in \mathbb{Z}} \psi_n e^{2\pi i (n+1) s}.
		\]
		Consequently, $\psi_n = \psi_n\circ \varphi$ for each $n \in \mathbb{Z}$. The ergodicity of $\varphi$ yields that $\psi_n$ is constant $\mu$-a.e. for each $n \in \mathbb{Z}$. Moreover, because $T \in  \mathcal{R} \cap \mathcal{R}'$ commutes with $\pi(g) \in \mathcal{R}$ and $\mathcal{W}_g \in \mathcal{R}'$ for arbitrary $g \in L^\infty(\Omega, \mu)$, and $\pi(g)\bm{1} = \mathcal{W}_g \bm{1}$, we deduce that
		\[
			(T\pi(g) \bm{1})(s) = (\pi(g) \Psi)(s) = \sum_{n \in \mathbb{Z}} g\psi_n e^{2\pi i ns}
		\]
		and
		\[
			(T\mathcal{W}_g \bm{1})(s) = (\mathcal{W}_g \Psi)(s) = \sum_{n \in \mathbb{Z}} \big(C_\varphi^n(g)\psi_n\big) e^{2\pi i ns}
		\]
		coincide. Hence, $C_\varphi^n(g)\psi_n = g \psi_n$ for all $n \in \mathbb{Z}$. Suppose that $\psi_n \neq 0$ for some $n \in \mathbb{Z}\setminus \{0\}$. Since $\psi_n\neq 0$ is constant $\mu$-a.e., we can divide to obtain $C_\varphi^n(g) = g$ for arbitrary $g \in L^\infty(\Omega, \mu)$. This cannot happen due to the ergodicity of $\varphi$ and non-atomicity of $(\Omega, \mu)$.
		
		Indeed, $C_\varphi^n(g) = g$ for all $g \in L^\infty(\Omega,\mu)$ means that $\varphi^n = \mathrm{id}$ $\mu$-a.e. (since $\Omega$ is compact metrizable, it suffices to test on a countable family of indicator functions of Borel sets separating points), so $\mu$-almost every $\varphi$-orbit is finite with at most $|n|$ points.
		
		Fix a countable base $\{U_j\}_{j\ge1}$ of the topology of $\Omega$. For each $j$, the set $E_j := \bigcup_{k=0}^{|n|-1} \varphi^{k}(U_j)$ is $\varphi$-invariant (up to a null set), hence $\mu(E_j) \in \{0,1\}$ by ergodicity. Let $J := \{j : \mu(E_j) = 1\}$ and $K := \bigcap_{j \in J} E_j \setminus \bigcup_{j \notin J} E_j$, which has full measure. If $\omega, \omega' \in K$, then $\omega$ and $\omega'$ lie in exactly the same sets $E_j$, which forces $\omega'$ to belong to the orbit $\mathcal{O}(\omega) = \{\varphi^{-k}(\omega) : 0 \le k < |n|\}$ of $\omega$ (otherwise, choosing $U_j \ni \omega'$ with $U_j \cap \mathcal{O}(\omega) = \emptyset$, which is possible since $\mathcal{O}(\omega)$ is finite, we would get $\omega' \in E_j$ but $\omega \notin E_j$); hence $K$ is contained in a single orbit of at most $|n|$ points.
		
		Thus $\mu$ is concentrated on a finite set, contradicting the non-atomicity of $\mu$. In conclusion, $\Psi(s, \omega) = \psi_0 \bm{1}(s, \omega)$. This yields that $(T - \psi_0 I_\mathcal{H})\bm{1} = 0$, but since $\bm{1}$ is separating for $\mathcal{R}$ and $(T - \psi_0 I_\mathcal{H}) \in \mathcal{R}$, we conclude that $T = \psi_0 I_\mathcal{H} \in \mathbb{C}I_\mathcal{H}$.
	\end{proof}
	
	\section{The lifted operator $\mathcal{T}_{\phi,\varphi}$ and its Brown measure}\label{sec:lifted-operator-brown-measures}
	
	Now, we introduce one of our main tools in the rest of the article: an averaged lift on the torus of the weighted translation operator $T_{\phi, \varphi}$ into the Hilbert space $\mathcal{H}$.
	
	\begin{definition}
		Let $T_{\phi, \varphi}$ be an ergodic weighted translation operator on $L^2(\Omega, \mu)$. We define the \emph{lifting of $T_{\phi,\varphi}$ to $\mathcal{H}$} as:
		\[
		(\mathcal{T}_{\phi,\varphi} \Xi)(s,\omega) := e^{2\pi i s} \phi(\omega) \Xi(s,\varphi(\omega)).
		\]
	\end{definition}
		
	Observe that $\mathcal{T}_{\phi, \varphi} = \pi(\phi) \Upsilon_\varphi$ belongs to the $\mathrm{II}_1$-factor $\mathcal{R}$ introduced in Definition~\ref{defi:Rfactor}. Accordingly, the overarching strategy to be developed in the final section is to apply the Haagerup--Schultz invariant subspace theorem to $\mathcal{T}_{\phi,\varphi}$ and show that some of the fibers of the resulting projections yield non-trivial hyperinvariant subspaces for $T_{\phi,\varphi}$. It is also worth noting that this lifting preserves the spectrum, namely
	\[
		\sigma(\mathcal{T}_{\phi,\varphi}) = \sigma(T_{\phi,\varphi}),
	\]
	although we will omit its proof because we will not need this fact here. To prepare for the application of the Haagerup--Schultz theorem, we now establish important features of the Brown measure of $\mathcal{T}_{\phi,\varphi}$. Some of these techniques can be glimpsed in \cite{MR3657415} for irrational rotations and \cite{MR2774314}.
	
	\begin{theorem}\label{thm:brown-measure-Tgeneral}
		Let $T_{\phi,\varphi} : L^2(\Omega,\mu) \to L^2(\Omega,\mu)$ be an ergodic weighted translation operator on a non-atomic probability space $(\Omega,\mu)$, such that
		\[
		\rho_\phi := \exp\left(\int_\Omega \log|\phi| \,\mathrm{d}\mu\right) > 0.
		\]
		Then, the Brown measure $\mu_{\phi, \varphi}$ of the lifting $\mathcal{T}_{\phi,\varphi}$ in the $\mathrm{II}_1$ factor $(\mathcal{R}, \tau)$ is the normalized arc-length Lebesgue measure on the circle of radius $\rho_\phi$ and centered at the origin.
	\end{theorem}
	
	\begin{proof}
		For each integer $n \geq 1$, define
		\[
			\phi_n(\omega) := \prod_{j = 0}^{n-1} \phi(C_\varphi^j(\omega)) \in L^\infty(\Omega, \mu).
		\]
		Using the covariance relation $\Upsilon_\varphi^k \pi(g) \Upsilon_\varphi^{-k} = \pi(C_\varphi^k(g))$ of Proposition \ref{prop:operators-properties-R} \ref{itemiv:prop:operators-properties-R} yields
		\[
			\mathcal{T}_{\phi, \varphi}^n = (\pi(\phi) \Upsilon_\varphi)^n = \pi(\phi_n) \Upsilon_\varphi^n.
		\]
		Hence,
		\[
			|\mathcal{T}_{\phi, \varphi}^n|^2 = (\mathcal{T}_{\phi, \varphi}^n)^* \mathcal{T}_{\phi, \varphi}^n = \Upsilon_\varphi^{-n} \pi(|\phi_n|^2) \Upsilon_\varphi^n = \pi(C_\varphi^{-n}(|\phi_n|^2)).
		\]
		Since $\pi : L^\infty(\Omega, \mu) \to \mathcal{R}$ is an injective unital $*$-homomorphism by Proposition \ref{prop:operators-properties-R} \ref{itemi:prop:operators-properties-R}, it preserves the continuous functional calculus on normal elements (and, in particular, on positive elements). Consequently,
		\[
			|\mathcal{T}_{\phi, \varphi}^n|^{2/n} = \pi(C_\varphi^{-n}(|\phi_n|^{2/n})).
		\]
		Indeed, the same reasoning leads to $h(|\mathcal{T}_{\phi,\varphi}^n|^{2/n}) = \pi(h(C_\varphi^{-n}(|\phi_n|^{2/n})))$ for every bounded continuous function $h \in C\big([0,+\infty)\big)$.
		
		Let $\nu_n \in \mathrm{Prob}([0,+\infty))$ denote the spectral distribution of $|\mathcal{T}_{\phi, \varphi}^n|^{2/n}$ with respect to the trace $\tau$. Then, by \eqref{eq:tracial_state_generators-Tgeneral} and the measure-invariance of $\varphi$,
		\begin{equation}\label{eq:h-igualdad}
			\int_0^{+\infty} h(t)\, \mathrm{d}\nu_n(t) = \tau\Big(\pi\big(h(C_\varphi^{-n}(|\phi_n|^{2/n}))\big)\Big) = \int_\Omega h(|\phi_n (\omega)|^{2/n}) \,\mathrm{d}\mu(\omega).
		\end{equation}
		Since $\log|\phi| \in L^1(\Omega, \mu)$ and $\varphi$ is ergodic, the \emph{Birkhoff's ergodic theorem} (see \eqref{eq:ergodic}) yields
		\[
			\frac{1}{n} \log |\phi_n(\omega)| = \frac{1}{n} \sum_{j = 0}^{n-1} \log |\phi(\varphi^j(\omega))| \underset{n \to \infty}{\longrightarrow} \int_\Omega \log |\phi|\, \mathrm{d}\mu = \log(\rho_\phi), \quad \text{for $\mu$-a.e. } \omega \in \Omega.  
		\]
		Therefore, $|\phi_n(\omega)|^{2/n} \to \rho_\phi^2$ for $\mu$-a.e. $\omega \in \Omega$. Applying the \emph{bounded convergence theorem} in \eqref{eq:h-igualdad} gives
		\[
			\lim_{n \to \infty} \int_0^{+\infty} h(t)\, \mathrm{d}\nu_n(t) = h(\rho_\phi^2), 
		\]
		for all bounded continuous function $h \in C([0,+\infty))$. In conclusion, $\nu_n$ converges weakly to the Dirac mass $\delta_{\rho_\phi^2}$ in $\mathrm{Prob}([0,+\infty))$.
		
		On the other hand, by \cite[Theorem 2.2]{MR2511586}, $\nu_n$ converges weakly to the pushforward measure $|\cdot|^2_*\mu_{\phi, \varphi}$. Hence, $|\cdot|^2_*\mu_{\phi, \varphi} = \delta_{\rho_\phi^2}$, showing that $\mu_{\phi, \varphi}$ is supported on the circle $\{z \in \mathbb{C} : |z| = \rho_\phi\}$.
		
		Our next step is to prove that $\mu_{\phi,\varphi}$ is rotation invariant. To do so, first observe that the unitary operator $\mathcal{U}_\beta : \mathcal{H} \to \mathcal{H}$, where $\beta \in [0,1)$, given by $(\mathcal{U}_\beta \Xi)(s) := \Xi(\{s + \beta\})$, yields the conjugation
		\[
		\mathcal{U}_\beta\mathcal{T}_{\phi,\varphi} \mathcal{U}_\beta^* = e^{2\pi i \beta} \mathcal{T}_{\phi,\varphi}.
		\]
		Note that $\mathcal{U}_\beta$ is \emph{not} decomposable, so $\mathcal{U}_\beta \notin \mathcal{R}$ and the unitary invariance $\Delta(UTU^*) = \Delta(T)$, $U \in \mathcal{R}$, cannot be applied directly. Instead, we use that $\mathrm{Ad}\,\mathcal{U}_\beta$ is the \emph{dual action} of $\mathbb{T}$ on $\mathcal{R}$. Indeed, a direct computation gives
		\[
		\mathcal{U}_\beta \pi(g) \mathcal{U}_\beta^* = \pi(g) \quad (g \in L^\infty(\Omega,\mu)) \qquad \text{and} \qquad \mathcal{U}_\beta \Upsilon_\varphi \mathcal{U}_\beta^* = e^{2\pi i\beta}\,\Upsilon_\varphi,
		\]
		so $\mathrm{Ad}\,\mathcal{U}_\beta$ maps the generators of $\mathcal{R}$ (and hence, by $\mathrm{WOT}$-continuity, $\mathcal{R} = \overline{\mathcal{R}_0}^{\mathrm{WOT}}$ itself) onto $\mathcal{R}$. Thus $\theta_\beta := \mathrm{Ad}\,\mathcal{U}_\beta|_{\mathcal{R}}$ is a $*$-automorphism of $\mathcal{R}$, with inverse $\theta_{-\beta}$. Moreover, $\mathcal{U}_\beta^*\bm{1} = \bm{1}$, so
		\[
		\tau(\theta_\beta(T)) = \langle \mathcal{U}_\beta T \mathcal{U}_\beta^*\bm{1}, \bm{1}\rangle_{\mathcal{H}} = \langle T\bm{1}, \bm{1}\rangle_{\mathcal{H}} = \tau(T), \qquad T \in \mathcal{R},
		\]
		i.e., $\theta_\beta$ is $\tau$-preserving. Since $\theta_\beta(\mathcal{T}_{\phi,\varphi} - \lambda I_\mathcal{H}) = e^{2\pi i\beta}\big(\mathcal{T}_{\phi,\varphi} - e^{-2\pi i\beta}\lambda I_\mathcal{H}\big)$, the invariance of $\Delta$ under $\tau$-preserving automorphisms (see Section~\ref{sec:preliminaries}) together with $\Delta(cT) = |c|\Delta(T)$ yields, after replacing $\beta$ by $-\beta$,
		\[
		\Delta (\mathcal{T}_{\phi,\varphi} - \lambda I_ \mathcal{H}) = \Delta (\mathcal{T}_{\phi,\varphi} - e^{2\pi i \beta}\lambda I_ \mathcal{H}), \quad\text{for all } \beta \in [0,1)
		\]
		and so, the function $p(\lambda) := \log\left(\Delta (\mathcal{T}_{\phi,\varphi} - \lambda I_ \mathcal{H})\right)$ is rotation invariant. Now, for a test function $\chi \in C_c^\infty(\mathbb{C})$, put $\chi_c(\lambda) := \chi(c\lambda)$. The Laplacian commutes with rotations, i.e. $(\nabla^2 \chi_c)(\lambda) = (\nabla^2 \chi)_c(\lambda) = (\nabla^2 \chi)(c\lambda)$, and $\mathrm{d}A$ is also rotation invariant. Therefore, by the definition of the Brown measure \eqref{eq:brown-measure-equation} (see, for instance, \cite{MR866489} or \cite[Sect. 2]{MR2511586}), doing the change of variables $\zeta = c^{-1}\lambda$ gives
		\[
		\int_\mathbb{C} \chi \mathrm{d}\mu_{\phi,\varphi} = \frac{1}{2\pi} \int_\mathbb{C} p(\lambda) (\nabla^2\chi)(\lambda)\,\mathrm{d}A(\lambda) = \frac{1}{2\pi} \int_\mathbb{C} p(\zeta) (\nabla^2\chi_c)(\zeta)\,\mathrm{d}A(\zeta) = \int_\mathbb{C} \chi_c \mathrm{d}\mu_{\phi,\varphi}.
		\]
		Since $C_c^\infty(\mathbb{C})$ is uniformly dense in $C_c(\mathbb{C})$, the image of $\mu_{\phi,\varphi}$ under $\lambda \mapsto e^{2\pi i\beta}\lambda$ equals $\mu_{\phi,\varphi}$. In conclusion, $\mu_{\phi,\varphi}$ is rotation invariant. Hence, $\mu_{\phi,\varphi}$ is a rotation invariant probability measure concentrated on the circle of radius $\rho_\phi$ and centered at the origin, and thus, $\mu_{\phi,\varphi}$ is exactly the normalized arc-length Lebesgue measure.
	\end{proof}

	\section{Proof of the main result}\label{sec:main-proof}
	
	Observe that our main result of the article (Theorem~\ref{thm:main-theorem}) is an immediate consequence of the following result, which recasts the statement in the language of von Neumann algebras and Brown measures to apply the Haagerup--Schultz invariant subspace theorem:

	\begin{theorem}
		Let $T_{\phi,\varphi} : L^2(\Omega,\mu) \to L^2(\Omega,\mu)$ be an ergodic weighted translation operator on a non-atomic probability space $(\Omega,\mu)$, such that
		\[
		\rho_\phi := \exp\left(\int_\Omega \log|\phi| \,\mathrm{d}\mu\right) > 0.
		\]
		Fix a sector $\Sigma_{\alpha, \beta} := \{r e^{2\pi i\theta} : 0 \leq r \leq r(T_{\phi, \varphi}) \text{ and } \alpha \leq \theta \leq \beta  \}$ for real numbers $\alpha, \beta$ such that $\beta -\alpha \in (0,1)$. Let $\mathcal{M} := \mathcal{M}_{\mathcal{T}_{\phi,\varphi}}(\Sigma_{\alpha, \beta})$ be the largest closed $\mathcal{T}_{\phi,\varphi}$-hyperinvariant subspace given by Theorem \ref{thm:haagerup-schultz-inv-subs} (i.e., the Brown measure of $\mathcal{T}_{\phi,\varphi}|_\mathcal{M}$ is concentrated on $\Sigma_{\alpha, \beta}$ and the projection  $P := P_{\mathcal{T}_{\phi,\varphi}}(\Sigma_{\alpha, \beta})$ belongs to $\mathcal{R}$). Let $s \mapsto P_s$ be the bounded measurable field on $\mathcal{B}(L^2(\Omega, \mu))$ representing $P$. Then, for a non-null set $F \subseteq [0,1)$,
		\[
		\mathcal{M}_s := \ran(P_s), \quad s \in F
		\]
		is a non-trivial closed hyperinvariant subspace for $T_{\phi, \varphi}$.
	\end{theorem}

	\begin{proof}
		Without loss of generality, we can assume that $\rho_\phi = 1$. As we proved in Theorem \ref{thm:II1factor-and-tracial-state-Tgeneral}, the von Neumann algebra
		\[
		\mathcal{R} := \Big(\{\pi(g) : g \in L^\infty(\Omega,\mu)\} \cup \{\Upsilon_\varphi,\Upsilon_\varphi^*\}\Big)''
		\]
		is a $\mathrm{II}_1$-factor with trace $\tau(T) = \langle T\bm{1},\bm{1} \rangle_{\mathcal{H}}$. Recall that $\mathcal{T}_{\phi, \varphi} = \pi(\phi) \Upsilon_\varphi$ belongs to $\mathcal{R}$. By the rotation invariance of the Brown measure $\mu_{\phi, \varphi}$ seen in Theorem \ref{thm:brown-measure-Tgeneral} and the fact that $r(\mathcal{T}_{\phi, \varphi}) = r(T_{\phi, \varphi})$, we deduce
		\[
		\mu_{\phi, \varphi}(\Sigma_{\alpha, \beta}) = \beta - \alpha \in (0,1).
		\]
		
		Then, the Haagerup--Schultz invariant subspace theorem (see Theorem \ref{thm:haagerup-schultz-inv-subs}) provides a projection $P := P_{\mathcal{T}_{\phi,\varphi}}(\Sigma_{\alpha, \beta}) \in \mathcal{R}$ such that:
		\begin{enumerate}[label=\normalfont{(\roman*)}, itemsep=-4pt,topsep=-5pt]
			\item $\tau(P)=\mu_{\phi, \varphi}(\Sigma_{\alpha, \beta})  \in (0,1)$. In particular, $P \neq 0_{\mathcal{H}}$ and $P \neq I_\mathcal{H}$ (because $\tau(0_\mathcal{H}) = 0$ and $\tau(I_\mathcal{H}) = 1$).
			\item $\mathcal{M} := \ran(P)$ is a non-trivial closed hyperinvariant subspace for $\mathcal{T}_{\phi , \varphi}$.
		\end{enumerate}
		By Proposition~\ref{prop:operators-properties-R}~\ref{itemii:prop:operators-properties-R}, $P$ is a decomposable projection, so it is represented by a bounded measurable field $s \mapsto P_s$. Then, by  Proposition~\ref{prop:decomposable-ops-properties}\ref{item2:prop:decomposable-ops-properties}, there exists a null set $M \subseteq [0,1)$ such that $P_s$ is a projection on $L^2(\Omega,\mu)$ for every $s \in [0,1) \setminus M$.

		Now, let us prove that $\mathcal{M}_s := \ran(P_s)$ is $T_{\phi, \varphi}$-hyperinvariant for a.e. $s \in [0,1)$. Observe that for each $A \in \{T_{\phi, \varphi}\}'$, we have that $\iota(A)$ commutes with $\mathcal{T}_{\phi, \varphi}$. Note that $\iota(A)$ need not belong to $\mathcal{R}$; it is here that we use that $\mathcal{M}$ is hyperinvariant with respect to the full commutant of $\mathcal{T}_{\phi,\varphi}$ in $\mathcal{B}(\mathcal{H})$ (see Remark~\ref{rem:HS-full-commutant}). Hence,
		\[
		(I_\mathcal{H} - P)\iota(A)P = 0_\mathcal{H}.
		\]
		The left-hand side operator is decomposable, and so it is represented by the measurable field $s \mapsto (I_{L^2(\Omega, \mu)} - P_s)AP_s$. Therefore, by Proposition \ref{prop:decomposable-ops-properties} \ref{item1:prop:decomposable-ops-properties}, there is a null set $N_A \subset [0,1)$ such that
		\begin{equation}\label{eq:hyperinv_A}
			(I - P_s)AP_s = 0, \quad \text{for every } s \in [0,1) \setminus N_A.
		\end{equation}
		To remove the dependence on $A$, consider the closed unit ball in the commutant $\{T_{\phi,\varphi}\}'$, i.e.
		\[
		\mathcal{C} := \big\{T \in \{T_{\phi,\varphi}\}' : \|T\| \leq 1\big\}.
		\]
		Since $L^2(\Omega, \mu)$ is separable, as a consequence of the Banach-Alaoglu theorem, the unit ball of $\mathcal{B}(L^2(\Omega,\mu))$ is $\mathrm{WOT}$-compact and metrizable with a compatible metric given by
		\[
		\mathrm{dist}(A_1,A_2) := \sum_{j,k \in \mathbb{Z}} \frac{|\langle (A_1 - A_2) v_j , v_k\rangle_{L^2(\Omega, \mu)}|}{2^{|j| + |k|}}.
		\]
		In particular, $\mathcal{C}$ is $\mathrm{WOT}$-separable. Let $\{A_n\}_{n \geq 1}$ be a countable $\mathrm{WOT}$-dense subset of $\mathcal{C}$ and set $N := \bigcup_{n \geq 1} N_{A_n}$, which is a null set in $[0,1)$. Fix $s \not\in N$ and $A \in \mathcal{C}$, and choose $A_{n_k} \to A$ in $\mathrm{WOT}$. For fixed $s$, the map $A \mapsto (I - P_s)AP_s$ is $\mathrm{WOT}$-continuous. Hence,
		\[
		(I - P_s)AP_s = \mathrm{WOT}\text{-}\!\!\!\lim_{k \to +\infty} (I - P_s)A_{n_k}P_s = 0
		\]
		By scaling to $\{T_{\phi, \varphi}\}'$, we conclude that \eqref{eq:hyperinv_A} holds for every $A \in \{T_{\phi, \varphi}\}'$ and all $s \in [0,1)\setminus N$. In conclusion, we have that $\mathcal{M}_s = \ran(P_s)$ is a closed $T_{\phi, \varphi}$-hyperinvariant subspace for every $s \in [0,1)\setminus(M\cup N)$.

		To conclude the proof, it remains to show that $\mathcal{M}_s = \ran(P_s)$ is non-trivial on a set of positive measure. Suppose, toward a contradiction, that
		\[
		F := \big\{s \in [0,1)\setminus(M \cup N) : P_s \notin \{0_{L^2(\Omega, \mu)}, I_{L^2(\Omega, \mu)}\}\big\}
		\]
		has Lebesgue measure zero, and set $E := \{s \in [0,1)\setminus(M \cup N) : P_s = I_{L^2(\Omega, \mu)}\}$. Then $P_s = \chi_{E}(s)\, I_{L^2(\Omega, \mu)}$ for a.e. $s \in [0,1)$, where $\chi_E$ denotes the characteristic function of $E$. By Proposition~\ref{prop:decomposable-ops-properties}\ref{item1:prop:decomposable-ops-properties}, the measurable field $s \mapsto \chi_{E}(s)\, I_{L^2(\Omega, \mu)}$ represents $D_{\chi_{E}}$, whence $P = D_{\chi_E}$. Since every operator of the form $D_h$ lies in $\mathcal{R}'$, it follows that $P \in \mathcal{R} \cap \mathcal{R}' = \mathbb{C} I_{\mathcal{H}}$. As $P$ is a projection, we must have $P = 0_{\mathcal{H}}$ or $P = I_{\mathcal{H}}$, contradicting $\tau(P) \in (0,1)$. In conclusion, $\mathcal{M}_s$ is a non-trivial hyperinvariant subspace for a set $s \in F$ of strictly positive Lebesgue measure, and the theorem is proved.
	\end{proof}

	\begin{remark}\label{rem:fibers-rotate}
		The covariance used in the proof of Theorem~\ref{thm:brown-measure-Tgeneral} gives a structural description of the hyperinvariant subspaces obtained above. For a Borel set $B \subseteq \mathbb{C}$, write $P(B) := P_{\mathcal{T}_{\phi,\varphi}}(B)$ and let $s \mapsto P_s(B)$ be the field representing it. Since $\theta_\beta = \mathrm{Ad}\,\mathcal{U}_\beta|_\mathcal{R}$ is a $\tau$-preserving automorphism of $\mathcal{R}$, it preserves Brown measures and the lattice of closed subspaces affiliated with $\mathcal{R}$; by the maximality in Theorem~\ref{thm:haagerup-schultz-inv-subs},
		\[
		\theta_\beta\big(P_{\mathcal{T}_{\phi,\varphi}}(B)\big) = P_{\theta_\beta(\mathcal{T}_{\phi,\varphi})}(B) = P_{e^{2\pi i\beta}\mathcal{T}_{\phi,\varphi}}(B) = P_{\mathcal{T}_{\phi,\varphi}}\big(e^{-2\pi i\beta}B\big),
		\]
		where the last equality holds because $c\,\mathcal{T}_{\phi,\varphi}$ ($|c|=1$) has the same invariant subspaces as $\mathcal{T}_{\phi,\varphi}$, and the Brown measure of $(c\,\mathcal{T}_{\phi,\varphi})|_\mathcal{M}$ is the image of that of $\mathcal{T}_{\phi,\varphi}|_\mathcal{M}$ under $z \mapsto cz$. On the other hand, $(\mathcal{U}_\beta P \,\mathcal{U}_\beta^*\Xi)(s) = P_{\{s+\beta\}}\Xi(s)$, so $\mathcal{U}_\beta P(B)\,\mathcal{U}_\beta^*$ is represented by $s \mapsto P_{\{s+\beta\}}(B)$. By Proposition~\ref{prop:decomposable-ops-properties}\ref{item1:prop:decomposable-ops-properties}, for each fixed $\beta \in [0,1)$,
		\[
		P_{\{s+\beta\}}(B) = P_s\big(e^{-2\pi i\beta}B\big) \qquad \text{for a.e. } s \in [0,1).
		\]
		In particular, for sectors, shifting the fiber parameter $s$ by $\beta$ amounts to rotating the sector $\Sigma_{\alpha,\beta'}$ by the angle $-2\pi\beta$: the hyperinvariant subspaces $\mathcal{M}_s$ produced by the proof form, up to null sets, a single rotation-covariant family indexed by the angular position of the sector.
	\end{remark}

	\bigskip

	\noindent\textbf{AI disclosure:} Following an initial query to Claude Opus 5.5 (Anthropic) on hyperinvariant subspaces for Bishop operators $T_\alpha$ via local spectral decompositions in $L^2[0,1)$ (see \cite{MR4208113, MONSALVETESIS}), the model suggested an operator-algebraic route by lifting $T_\alpha$ into a $\mathrm{II}_1$-factor. The authors independently developed and formalized the full construction and extended it to general ergodic weighted translation operators $T_{\phi,\varphi}$. The authors take full responsibility for the mathematical correctness and content of this article.
	
	\noindent\textbf{Acknowledgements:} The authors would like to express their gratitude to Adrián Llinares for his assistance.

	\bibliographystyle{abbrv}
	\bibliography{bishop_bibliography}
	
\end{document}